\documentclass[11pt,a4paper]{amsart}

\usepackage[T1]{fontenc}
\usepackage{lmodern}
\usepackage{amsmath,amssymb,amsthm}
\usepackage[margin=1.1in]{geometry}
\usepackage{graphicx}
\usepackage{booktabs}
\usepackage{xcolor}
\usepackage[colorlinks=true,linkcolor=blue!55!black,citecolor=blue!55!black,urlcolor=blue!55!black]{hyperref}
\usepackage{orcidlink}

\numberwithin{equation}{section}

\newtheorem{thmx}{Theorem}

\newtheorem{theorem}{Theorem}[section]
\newtheorem{proposition}[theorem]{Proposition}
\newtheorem{lemma}[theorem]{Lemma}

\theoremstyle{definition}

\theoremstyle{remark}
\newtheorem{remark}[theorem]{Remark}

\newcommand{\bo}{\mathcal{O}}
\newcommand{\so}{o}
\newcommand{\ds}{\displaystyle}
\newcommand{\dint}{\displaystyle\int}
\newcommand{\dsum}{\displaystyle\sum}
\newcommand{\dx}{\,{\rm d}x}
\newcommand{\eqskip}{\vspace*{2mm}\\}
\newcommand{\R}{\mathbb{R}}

\newcommand{\B}{\mathbb{B}}
\newcommand{\Sp}{\mathbb{S}}

\newcommand{\fr}[2]{\frac{\ds #1}{\ds #2}}
\newcommand{\dd}{{\rm d}}

\begin{document}

\title[P\'olya's conjecture for spherical geodesic balls]{Critical radii for P\'olya's conjecture on spherical geodesic balls}
\author[P. Freitas]{Pedro Freitas\ \orcidlink{0000-0002-2007-5259}}
\author[I. Salavessa]{Isabel Salavessa\ \orcidlink{0000-0002-2858-0823}}
\address{Grupo de F\'{\i}sica Matem\'{a}tica, Instituto Superior T\'{e}cnico, Universidade de Lisboa, Av. Rovisco Pais, 1049-001 Lisboa, Portugal}
\email{pedrodefreitas@tecnico.ulisboa.pt}
\address{Grupo de F\'{\i}sica Matem\'{a}tica, Instituto Superior T\'{e}cnico, Universidade de Lisboa, Av. Rovisco Pais, 1049-001 Lisboa, Portugal}
\email{isabel.salavessa@tecnico.ulisboa.pt}

\date{28 December 2026}

\begin{abstract}
We show that P\'olya's conjecture for the Dirichlet eigenvalues is satisfied in every dimension by all geodesic balls of the unit sphere with radius at most $t_{c}:=\arcsin(1/\sqrt{3})$. This constant is shown to be optimal, in the sense that for any larger radius the conjecture fails in all sufficiently high dimensions. The eigenvalues responsible for this correspond to whispering gallery modes whose degree grows with the dimension, whereas for each fixed eigenvalue the critical radius converges to $\arccos(2/e)>t_{c}$. When the dimension lies between two and fifteen we determine the exact range of radii for which the conjecture holds, by proving that a geodesic ball satisfies P\'olya's inequality for all eigenvalues if and only if it does so for the first -- in dimension two these are the balls contained in a hemisphere. This is no longer the case from dimension sixteen onwards. The proofs are based on a sharp bound for the phase of Ferrers functions and, in dimensions three and higher, on an upper bound for the counting function of geodesic balls in spaces of constant curvature, where the effect of the curvature is explicit.
\end{abstract}
\keywords{Laplace operator; eigenvalues; geodesic balls; P\'{o}lya's conjecture}
\subjclass[2020]{\text{Primary:  35P15; 35P20; Secondary: 35J05, 35J25}}
\maketitle

%=====================================================================
\section{Introduction and main results}\label{sec:intro}
%=====================================================================

In 1954 P\'olya~\cite{poly1} conjectured that the eigenvalues of the Dirichlet Laplacian on a bounded planar domain are never smaller than the leading term in Weyl's law, and a few years later he was able to prove that this is indeed the case for domains which tile the plane~\cite{poly2}. For a bounded domain $\Omega$ in a Riemannian manifold of dimension $n$ with Dirichlet eigenvalues $0<\lambda_1(\Omega)\leq\lambda_2(\Omega)\leq\cdots$, the corresponding inequality reads
\begin{equation}\label{polya}
 \lambda_k(\Omega) \geq P_k(\Omega) := 4\pi^2\left(\fr{k}{\omega_n|\Omega|}\right)^{2/n}, \;\; k=1,2,\dots,
\end{equation}
where $\omega_n$ is the volume of the unit ball $\B^n$ in $\R^n$. Denoting by $N_\Omega(\lambda)$ the number of eigenvalues which are not larger than $\lambda$, this is equivalent to
\begin{equation}\label{polyacount}
 N_\Omega(\lambda) \leq W(\Omega,\lambda) := c_n|\Omega|\lambda^{n/2}, \;\;\mbox{ with } c_n := \fr{\omega_n}{(2\pi)^n},
\end{equation}
for all positive $\lambda$. In Euclidean space the conjecture remains open for general domains. It is known to hold with a smaller constant~\cite{bere,liya}, for certain Cartesian products~\cite{lapt}, and, more recently, the present authors proved the result for some families of domains which do not tile the whole space~\cite{frsa}, while Filonov, Levitin, Polterovich and Sher proved it for the disk and for balls in any dimension~\cite{flps1}.

On a general manifold there will be domains for which~\eqref{polya} is not satisfied, and it becomes natural to try to understand which geometric properties decide whether or not this is the case. In constant negative curvature Dai and Zhao~\cite{dazh} have shown that all geodesic balls satisfy an inequality which is stronger than~\eqref{polya}.
Positive curvature, on the other hand, acts in the opposite direction, and spheres provide a natural setting in which to study the transition between the two situations. Let thus $C_t$ denote a geodesic ball of radius $t\in(0,\pi)$ in the unit sphere $\Sp^n$, $n\geq 2$. As $t$ approaches zero $C_t$ becomes close to a Euclidean ball, while as $t$ approaches $\pi$ the first eigenvalue converges to zero and~\eqref{polya} cannot hold. In the case of the hemisphere, where $t=\pi/2$, the different eigenvalues are $\lambda=d(d+n-1)$, with $d$ a positive integer, and we have
\begin{equation}\label{hemisphere}
 \left[n!\,N_{C_{\pi/2}}(\lambda)\right]^2 = \prod_{i=0}^{n-1}(d+i)(d+n-1-i) \geq \lambda^n = \left[n!\,W(C_{\pi/2},\lambda)\right]^2,
\end{equation}
with equality if and only if $n=2$. Hence in dimension three and higher P\'olya's inequality fails at the top of every cluster of eigenvalues of the hemisphere, whereas in dimension two it is satisfied and becomes an equality there -- these facts, and much more precise results for hemispheres, may be found in~\cite{frmasa}, the two-dimensional case being due to B\'erard and Besson~\cite{bebe}.

The purpose of this paper is to determine up to which radius the conjecture is satisfied, and is part of a program we have been developing with the aim of understanding the behaviour of eigenvalues on spheres and other manifolds~\cite{frmasa,frsa,frsa2,frwa}. To this end, we define the critical radius of the $k^{\rm th}$ eigenvalue by
\begin{equation}\label{critical}
 t_k(n) := \sup\left\{T\in(0,\pi): \lambda_k(C_t)\geq P_k(C_t) \mbox{ for all } t\in(0,T)\right\},
\end{equation}
where $C_t\subset\Sp^n$, and that of the whole spectrum by $t^*(n):=\ds\inf_{k\geq 1}t_k(n)$. In this way, $t^*(n)$ is the largest number $T$ for which all geodesic balls of radius smaller than $T$ satisfy~\eqref{polya} for all $k$. Our first result identifies the largest radius which may be used in all dimensions.

\begin{thmx}\label{thmall}
Let $t_c:=\arcsin(1/\sqrt{3})$.

\smallskip\noindent
{\rm (i)} For every $n\geq 2$ and every $t\in(0,t_c]$, we have $\lambda_k(C_t)>P_k(C_t)$ for all $k\geq 1$.

\smallskip\noindent
{\rm (ii)} For every $t\in(t_c,\pi)$ there exists $n_0=n_0(t)$ such that, if $n\geq n_0$, inequality~\eqref{polya} is not satisfied on $C_t\subset\Sp^n$ for some $k$.

\smallskip\noindent
Furthermore, $t^*(n)>t_c$ for all $n\geq 2$, and $\ds\lim_{n\to+\infty}t^*(n)=t_c$.
\end{thmx}

When $t$ is close to $t_c$ the eigenvalues responsible for part~(ii) have an order which grows exponentially with the dimension, while for a fixed eigenvalue the situation is different. In order to compare the two, let $\lambda_{\ell,1}(C_t)$ be the smallest eigenvalue of $C_t$ whose eigenfunctions have a spherical harmonic of degree $\ell$ on $\Sp^{n-1}$ as angular part, and let $D_n(\ell)$ be the number of linearly independent spherical harmonics of degree at most $\ell$.

\begin{thmx}\label{thmfixed}
{\rm (i)} For every fixed $k\geq 1$ we have
\begin{equation}\label{fixedk}
 \lim_{n\to+\infty}t_k(n) = \arccos(2/e) \;\;\mbox{ and }\;\; \lim_{n\to+\infty}\fr{\lambda_k(C_t)}{P_k(C_t)} = \fr{e^2}{4}\cos^2 t, \;\;(0<t<\pi/2).
\end{equation}

\smallskip\noindent
{\rm (ii)} Let $\xi>0$ be fixed, and write $\ell=\lfloor\xi n\rfloor$ and $k=D_n(\ell)$. Then, for every $t\in(0,\pi/2)$,
\begin{equation}\label{gallery}
 \lim_{n\to+\infty}\fr{\lambda_{\ell,1}(C_t)}{P_k(C_t)} = \fr{e^2}{4}\left[(2\xi+1)^2-\sin^2 t\right]\fr{\xi^{2\xi}}{(1+\xi)^{2\xi+2}}.
\end{equation}
\end{thmx}

Since $\arccos(2/e)\approx 0.7440$ is larger than $t_c\approx 0.6155$, the limit in the dimension and the infimum over the eigenvalues cannot be interchanged. To understand why this is, we note that for large $n$ the eigenfunctions in part~(ii) are concentrated close to the boundary. They are known as whispering gallery modes, after Lord Rayleigh's study of the gallery of St Paul's Cathedral~\cite{rayl} -- see also~\cite{nggr} for the case of Euclidean balls in dimensions two and three. There are at least $D_n(\ell)$ eigenvalues which are not larger than $\lambda_{\ell,1}(C_t)$, and thus~\eqref{polya} fails for this value of $k$ and $n$ large if the right-hand side of~\eqref{gallery} is smaller than one. As $\xi$ goes to zero this expression converges to that in~\eqref{fixedk}, while as $\xi$ goes to infinity it converges to one and, as we shall see in Section~\ref{sec:high}, for $t\in(0,\pi/2)$ it does so from below if and only if $t>t_c$. The two constants thus correspond to the two extreme cases, namely, that of eigenfunctions whose degree remains bounded as the dimension increases, and that of whispering gallery modes whose degree is much larger than the dimension.

In low dimensions, on the other hand, the critical radius does turn out to be determined by a fixed eigenvalue, namely the first. In order to state this precisely, we note that $\lambda_1(C_t)/P_1(C_t)$ is a strictly decreasing function of $t$ (see Proposition~\ref{monotone} below), and thus $t_1(n)$ is the unique radius for which $\lambda_1(C_t)=P_1(C_t)$.

\begin{thmx}\label{thmlow}
Let $2\leq n\leq 15$. Then $C_t\subset\Sp^n$ satisfies~\eqref{polya} for all $k$ if and only if it does so for $k=1$, that is, if and only if $t\leq t_1(n)$. In particular, $t^*(n)=t_1(n)$ and $t^*(2)=\pi/2$.

On the other hand, $t^*(n)<t_1(n)$ for all $n\geq 16$.
\end{thmx}

When $n=3$ the radius $t_1(3)=1.45198\dots$ is the solution of $(\pi^2/t^2-1)^{3/2}(2t-\sin 2t)=6\pi$, while its values in the remaining dimensions are given in Table~\ref{tab:low}. The two-dimensional case has a short proof, which also yields that all circular sectors of radius at most $\pi/2$ in $\Sp^2$ satisfy~\eqref{polya} with strict inequality -- see Propositions~\ref{twodim} and~\ref{sectors}. In the remaining dimensions we have to resort to the computer in order to check a finite number of inequalities, for $n$ up to $15$ in the first part of the theorem and for $n$ up to $309$ in the second, and this is done using interval arithmetic.

We follow the approach initiated in~\cite{flps1} for Euclidean balls, which consists in separating variables, bounding the number of eigenvalues of each of the radial problems by the integer part of a phase function plus one quarter, and then estimating the resulting sum. For the radial problems we use a comparison argument starting at the equator, which is in the spirit of that used by Szeg\H{o} for the zeros of ultraspherical polynomials~\cite[\S 6.3 (2)]{szeg}. As for the sum, instead of counting lattice points below the graph of the phase function, when $n\geq 3$ we bound the multiplicities of the spherical harmonics by integrals of a convex function. This leads to the following result, which we believe to be new and of independent interest, and where, for a real number $z$, we write $[z]_+=\max\{z,0\}$.

\begin{thmx}\label{thmphase}
Let $n\geq 3$ and $\kappa\in\{-1,0,1\}$, and let $B_R$ be a geodesic ball of radius $R$ in the simply connected space of dimension $n$ and constant curvature $\kappa$, where $R\leq\pi/2$ if $\kappa=1$. Denote by $r$ the distance to the centre of $B_R$, and let $s_\kappa(r)$ be equal to $\sinh r$, $r$ and $\sin r$ when $\kappa$ equals $-1$, $0$ and $1$, respectively. Then, for every $\lambda>0$,
\begin{equation}\label{phasespace}
 N_{B_R}(\lambda) \leq c_n\dint_{B_R}\left[\lambda + \kappa\,\fr{(n-1)^2}{4} - \fr{(n-1)^2}{12\,s_\kappa(r)^2}\right]_+^{n/2}\dd v.
\end{equation}
\end{thmx}

There are thus two corrections to the leading term in Weyl's law. The first is due to the curvature, and is the difference between the eigenvalue and the energy of the corresponding radial problems. The second comes from the multiplicities, which are products of equally spaced factors, and does not depend on the curvature except through the function $s_\kappa$. When $\kappa=1$ the two compete, and the expression in square brackets in~\eqref{phasespace} equals
\[
 \lambda + \fr{(n-1)^2}{12}\left(3-\fr{1}{\sin^2 r}\right).
\]
The points at a distance smaller than $t_c$ from the centre thus contribute to P\'olya's inequality being satisfied, while those which are further away contribute against it, and part~(i) of Theorem~\ref{thmall} follows at once from this. When $\kappa$ is zero the first correction vanishes, while when it is minus one both have the right sign, and~\eqref{phasespace} improves upon P\'olya's inequality for Euclidean balls~\cite{flps1} and upon its version for hyperbolic balls, namely, $\lambda_k(B_R)>\frac{(n-1)^2}{4}+P_k(B_R)$~\cite{dazh}, in dimensions three and higher. Different improvements in these two cases may be found in~\cite[Theorem~1.8]{gumiwazh} and in~\cite[Theorem~1.1]{dazh}, respectively. The first is of the same order as the second term in Weyl's law, and thus better than~\eqref{phasespace} for large $\lambda$, while the second is of the same order in $\lambda$ as that in~\eqref{phasespace}, and better for large $\lambda$ if the radius is also large.

The paper is structured as follows. In the next section we separate variables and prove the bound for the phase. In Section~\ref{sec:level} we compare the contribution of each radial level with an integral and apply this to the two-dimensional case, while in Section~\ref{sec:higher} we prove Theorem~\ref{thmphase} and the first part of Theorem~\ref{thmall}. The first eigenvalue is considered in Section~\ref{sec:first}, while Section~\ref{sec:high} contains the proofs of Theorem~\ref{thmfixed} and of the second part of Theorem~\ref{thmall}. The proof of Theorem~\ref{thmlow} is completed in Section~\ref{sec:low}, and in the last section we present some numerical results and discuss some open questions.

\subsection*{The role of the dimension}
It was not clear to us from the outset that there should exist a positive radius for which~\eqref{polya} is satisfied in all dimensions, or even whether the situation would improve or become worse as the dimension increases. The scalar curvature of $\Sp^n$ is $n(n-1)$, and the volume element of a geodesic ball is only close to that of a Euclidean ball for radii which are small when compared with $n^{-1/2}$, which might lead one to expect that $t^*(n)$ converges to zero. This is indeed what happens in the case of the lunes considered in~\cite{frsa2}, for which the critical angle is of the order of $1/n$.

The reason why geodesic balls behave in a different way is that the margin by which Euclidean balls satisfy P\'olya's inequality also increases with the dimension, and that it does so at the same rate as the effect of the curvature. To see this, it is sufficient to replace the expression in square brackets in~\eqref{phasespace} by its largest value, which is attained on the boundary of $B_R$. This yields
\begin{equation}\label{gap}
 \lambda_k(B_R) > P_k(B_R) + \fr{(n-1)^2}{12}\left(\fr{1}{s_\kappa(R)^2}-3\kappa\right), \;\; k=1,2,\dots,
\end{equation}
for $n\geq 3$ and $R$ as in Theorem~\ref{thmphase}. In the case of the Euclidean ball of radius one, the difference between $\lambda_k$ and $P_k$ is thus always larger than $(n-1)^2/12$, while on the sphere the curvature is responsible for a loss of $(n-1)^2/4$. Since both quantities are proportional to $(n-1)^2$, the radius for which they cancel does not depend on the dimension, and the number three in the definition of $t_c$ is the quotient between the two constants. In geometric terms, the last term in~\eqref{gap} equals $\frac{1}{12}\left[H^2-2\kappa(n-1)^2\right]$, where $H$ denotes the mean curvature of $\partial B_R$, that is, the sum of its principal curvatures. What is required on the sphere is thus that the boundary be sufficiently curved, while that of a lune is totally geodesic except at the edge, whatever the angle. For the hemisphere, where $H$ vanishes, \eqref{gap} reads $\lambda_k(C_{\pi/2})>P_k(C_{\pi/2})-\frac{(n-1)^2}{6}$, which should be compared with the asymptotically sharp inequality $\lambda_k(C_{\pi/2})\geq P_k(C_{\pi/2})-\frac{(n-1)(n-2)}{6}$ of~\cite[Theorem~B]{frmasa}.

In each fixed dimension~\eqref{gap} is not optimal, because we have only considered the value on the boundary, and also because~\eqref{phasespace} does not include the effect of the boundary condition, which is responsible for the second term in Weyl's law. Both effects are favourable, and this is why $t^*(n)$ is larger than $t_c$. As the dimension increases, however, the volume of a ball becomes concentrated close to its boundary, and the effect of the boundary condition becomes small when compared with the eigenvalues -- for those in part~(ii) of Theorem~\ref{thmfixed}, for instance, it follows from~\eqref{elementary} that the quotient between the two is at most of the order of $n^{-2/3}$. High dimensions are thus the least favourable, and in the limit there is nothing left except~\eqref{gap}. More precisely, on the sphere the constant multiplying $(n-1)^2$ in~\eqref{gap} cannot be increased for any radius smaller than $\pi/2$ if the inequality is to hold in all dimensions, as may be seen by letting $\xi$ go to infinity in~\eqref{gallery} and using~\eqref{polyalarge}.

%=====================================================================
\section{Separation of variables and a bound for the phase}\label{sec:phase}
%=====================================================================

We begin by recalling how the eigenvalues of $C_t$ are obtained by separation of variables (see also~\cite{bofr} for the first eigenvalue on more general manifolds). Let $(\theta,\omega)\in(0,t)\times\Sp^{n-1}$ be geodesic polar coordinates around the centre of $C_t$. Looking for eigenfunctions of the form $(\sin\theta)^{-(n-1)/2}u(\theta)Y(\omega)$, where $Y$ is a spherical harmonic of degree $\ell$ on $\Sp^{n-1}$, we are led to the problem
\begin{equation}\label{radial}
 -u'' + \fr{\nu^2-\frac{1}{4}}{\sin^2\theta}\,u = Eu \;\mbox{ on } (0,t), \;\; u(\theta)=\bo\left(\theta^{\nu+1/2}\right) \mbox{ as } \theta\to 0^+, \;\; u(t)=0,
\end{equation}
with
\begin{equation}\label{parameters}
 \nu = \nu_\ell := \ell + \fr{n-2}{2} \;\;\mbox{ and }\;\; E := \lambda + \fr{(n-1)^2}{4}.
\end{equation}
For each $\nu\geq 0$ and $E>0$, we denote by $n_\nu(E)=n_\nu(E;t)$ the number of eigenvalues of~\eqref{radial} which are not larger than $E$, and by $m_n(\ell)$ the dimension of the space of spherical harmonics of degree $\ell$ on $\Sp^{n-1}$. For every non-negative integer $L$ we have
\begin{equation}\label{multiplicity}
 D_n(L) := \dsum_{\ell=0}^{L} m_n(\ell) = \dbinom{L+n-1}{n-1} + \dbinom{L+n-2}{n-1},
\end{equation}
and we let $D_n(L):=0$ when $L$ is negative. With this notation,
\begin{equation}\label{countsum}
 N_{C_t}(\lambda) = \dsum_{\ell=0}^\infty m_n(\ell)\,n_{\nu_\ell}(E).
\end{equation}

Assume now that $t\leq\pi/2$. The functions $n_\nu(E)$ will be compared with
\begin{equation}\label{phase}
 g_E(\nu) := \fr{1}{\pi}\dint_0^t\left[E - \fr{\nu^2}{\sin^2\theta}\right]_+^{1/2}\dd\theta, \;\;(\nu\geq 0).
\end{equation}
Let $V:=\sqrt{E}\sin t$. Then $g_E(\nu)$ vanishes for $\nu\geq V$, while an elementary computation shows that for $\nu\in[0,V)$
\begin{equation}\label{closedform}
 \begin{array}{lll}
  g_E(\nu) & = & \ds \fr{\sqrt{E}}{\pi}\arccos\left(\fr{\sqrt{E}\cos t}{\sqrt{E-\nu^2}}\right) - \fr{\nu}{\pi}\arccos\left(\fr{\nu\cot t}{\sqrt{E-\nu^2}}\right),\eqskip
  g_E'(\nu) & = & \ds -\fr{1}{\pi}\arccos\left(\fr{\nu\cot t}{\sqrt{E-\nu^2}}\right).
 \end{array}
\end{equation}
In particular, $g_E$ is decreasing and convex on $[0,V]$, with $g_E'(0)=-\frac{1}{2}$, and thus $-\frac{1}{2}\leq g_E'\leq 0$. When $t=\pi/2$ we simply have $g_E(\nu)=\frac{1}{2}(\sqrt{E}-\nu)$.

\begin{theorem}\label{phasebound}
Let $0<t\leq\pi/2$. Then, for every $\nu\geq 0$ and $E>0$,
\[
 n_\nu(E) \leq \left\lfloor g_E(\nu) + \fr{1}{4}\right\rfloor,
\]
with equality when $t=\pi/2$.
\end{theorem}

The corresponding results for the radial problems on Euclidean and hyperbolic balls are~\cite[Proposition~3.1]{flps1} and~\cite[Proposition~3.1]{dazh}, respectively. In those cases one may use the behaviour of the solutions at infinity, which is not possible on the sphere. We shall use the equator $\theta=\pi/2$ instead, where the solutions are known explicitly. Let $\mu:=\sqrt{E}$. The solution of the differential equation in~\eqref{radial} which is regular at zero is, up to a multiplicative constant,
\begin{equation}\label{ferrers}
 u(\theta) = \sqrt{\sin\theta}\;{\sf P}^{-\nu}_{\mu-1/2}(\cos\theta),
\end{equation}
where ${\sf P}$ denotes the Ferrers function of the first kind~\cite[\S 14.3]{nist}, and by Sturm's oscillation theorem $n_\nu(\mu^2;t)$ is equal to the number of zeros of $u$ in $(0,t]$. In what follows we assume that $\mu>\nu$ and write
\[
 a := \fr{\mu-\nu}{2} \;\;\mbox{ and }\;\; b := \fr{\mu+\nu}{2}.
\]

\begin{lemma}\label{equator}
There exists a positive constant $c$ such that $u(\pi/2)=c\sin\left((a+\frac{1}{4})\pi\right)$ and $u'(\pi/2)=c\,\tau\cos\left((a+\frac{1}{4})\pi\right)$, where
\[
 \tau := 2\,\fr{\Gamma\left(a+\frac{3}{4}\right)\Gamma\left(b+\frac{3}{4}\right)}{\Gamma\left(a+\frac{1}{4}\right)\Gamma\left(b+\frac{1}{4}\right)}.
\]
Furthermore, if $a\geq\frac{3}{4}$ then
\[
 1 < \fr{\tau}{\sqrt{\mu^2-\nu^2}} < 1 + \delta_0, \;\;\mbox{ where } \delta_0 := \fr{1}{32a^2} + \fr{1}{32b^2}.
\]
\end{lemma}

\begin{proof}
The first part follows from the values of ${\sf P}^{-\nu}_{\mu-1/2}$ and of its derivative at zero~\cite[14.5.1 and 14.5.2]{nist}, together with the reflection formula for the Gamma function. Since $\mu^2-\nu^2=4ab$, the quotient in the second part equals $1/(\varphi(a)\varphi(b))$, where, for positive $z$,
\[
 \varphi(z) := \sqrt{z}\,\fr{\Gamma\left(z+\frac{1}{4}\right)}{\Gamma\left(z+\frac{3}{4}\right)} = \sqrt{\fr{2z}{\pi}}\dint_0^{+\infty}\fr{e^{-2zx}}{\sqrt{\sinh x}}\dx,
\]
as may be seen by making the change of variables $s=e^{-2x}$ in the integral defining the Beta function $B(z+\frac{1}{4},\frac{1}{2})$. For positive $x$ we have $x<\sinh x<xe^{x^2/6}$, and hence
\[
 \fr{1}{\sqrt{x}}\left(1-\fr{x^2}{12}\right) < \fr{1}{\sqrt{\sinh x}} < \fr{1}{\sqrt{x}}.
\]
Integrating this we obtain $1-\frac{1}{64z^2}<\varphi(z)<1$. As $b\geq a\geq\frac{3}{4}$, both $\varepsilon_1:=\frac{1}{64a^2}$ and $\varepsilon_2:=\frac{1}{64b^2}$ are at most $\frac{1}{36}$, and thus
\[
 1 < \fr{1}{\varphi(a)\varphi(b)} < \fr{1}{(1-\varepsilon_1)(1-\varepsilon_2)} < 1 + \fr{\varepsilon_1+\varepsilon_2}{(1-\varepsilon_1)(1-\varepsilon_2)} < 1 + 2(\varepsilon_1+\varepsilon_2) = 1 + \delta_0,
\]
as desired.
\end{proof}

\begin{proof}[Proof of Theorem~\ref{phasebound}]
We first consider the case $t=\pi/2$. If $\mu=\nu+\frac{1}{2}$ then $u$ is a multiple of $(\sin\theta)^{\nu+1/2}$, which is positive, and so there are no eigenvalues below $(\nu+\frac{1}{2})^2$ (in particular, both sides of the inequality vanish when $\mu\leq\nu$). By Lemma~\ref{equator} the eigenvalues are thus the numbers $\mu^2$ for which $a+\frac{1}{4}$ is a positive integer, that is, $\mu=\nu+2j-\frac{1}{2}$, $j=1,2,\dots$, and $n_\nu(\mu^2;\pi/2)=\lfloor a+\frac{1}{4}\rfloor$, as stated. Let $J$ denote this number. Since $n_\nu(E;t)$ is non-decreasing in $t$, there is nothing left to prove if $J=0$, and we shall assume from now on that $J\geq 1$, so that $a\geq\frac{3}{4}$.

Let $q(\theta):=\mu^2-\nu^2/\sin^2\theta$, which is positive for $\theta\in(\theta_*,\pi/2]$, where $\sin\theta_*=\nu/\mu$. We now perform the change of variables
\[
 \zeta(\theta) := \dint_{\theta_*}^\theta\sqrt{q(x)}\dx, \;\; w(\zeta) := q(\theta)^{1/4}u(\theta),
\]
which transforms the equation in~\eqref{radial} into
\begin{equation}\label{liouville}
 w'' + (1+\delta)w = 0, \;\;\delta = \fr{1}{q}\left[\fr{s}{4} + \fr{\nu^2 s(3s-2)}{2q} + \fr{5\nu^4s^2(s-1)}{4q^2}\right], \;\; s=\fr{1}{\sin^2\theta},
\end{equation}
for $\zeta\in(0,a\pi]$, since $\zeta(\pi/2)=\pi g_E(\nu)|_{t=\pi/2}=a\pi$. As $\theta$ increases from $\theta_*$ to $\pi/2$, $s$ decreases to one and $q$ increases to $\mu^2-\nu^2$ (or is constant, if $\nu=0$), so that $\delta$ is a positive and decreasing function whose value at the equator is
\[
 \fr{1}{4(\mu^2-\nu^2)} + \fr{\nu^2}{2(\mu^2-\nu^2)^2} = \fr{\mu^2+\nu^2}{4(\mu^2-\nu^2)^2} = \delta_0.
\]

Let $\beta:=(a+\frac{1}{4}-J)\pi\in[0,\pi)$. We claim that $w$ has a zero in the interval $I:=[a\pi-\beta,a\pi]$, whose left end point is $(J-\frac{1}{4})\pi>0$. If $\beta=0$ then $w(a\pi)=0$. Assume thus that $\beta$ is positive and that $w$ does not vanish on $I$. Since $q'(\pi/2)=0$, it follows from Lemma~\ref{equator} that, multiplying $w$ by a constant if necessary, we have
\[
 w(a\pi) = \sin\beta, \;\; w'(a\pi) = \sigma\cos\beta, \;\;\mbox{ with } \sigma=\fr{\tau}{\sqrt{\mu^2-\nu^2}}\in(1,1+\delta_0),
\]
and $w>0$ on $I$. We compare $w$ with $v(\zeta):=\sin(\zeta-a\pi+\beta)$. The function $h:=wv'-w'v$ satisfies $h'=\delta wv\geq 0$ on $I$ and equals $w(a\pi-\beta)>0$ at the left end point. It is thus positive and, since $(w/v)'=-h/v^2$, the quotient $w/v$ is decreasing. Its value at $a\pi$ is one, and so $w\geq v$ on $I$, yielding
\[
 h(a\pi) > \dint_I\delta wv\,\dd\zeta \geq \delta_0\dint_I v^2\,\dd\zeta = \fr{\delta_0}{2}\left(\beta-\sin\beta\cos\beta\right).
\]
On the other hand, $h(a\pi)=(1-\sigma)\sin\beta\cos\beta$. If $\cos\beta\geq 0$ this is not positive, while if $\cos\beta<0$ it is smaller than $\delta_0\sin\beta|\cos\beta|$, which is at most $\frac{1}{2}\delta_0(\beta+\sin\beta|\cos\beta|)$ as $\beta\geq\sin\beta$. In both cases we have a contradiction, which proves the claim.

The largest zero of $w$ in $(0,a\pi]$ is thus not smaller than $(J-\frac{1}{4})\pi$. Since $\delta>0$, by Sturm's comparison theorem to the left of each zero of $w$ which is larger than $\pi$ there is another one at a distance smaller than $\pi$. In this way we obtain $J$ zeros $\zeta_1<\cdots<\zeta_J$ of $w$ satisfying $\zeta_j\geq(j-\frac{1}{4})\pi$, $j=1,\dots,J$, and since $u$ has exactly $J$ zeros in $(0,\pi/2]$, these correspond to all of them. If now $t\leq\pi/2$ and $k=n_\nu(E;t)\geq 1$, the $k^{\rm th}$ zero of $u$ is not larger than $t$, and we conclude that
\[
 \left(k-\fr{1}{4}\right)\pi \leq \zeta_k \leq \zeta(t) = \pi g_E(\nu),
\]
which is the desired bound.
\end{proof}

\begin{remark}
When $\mu-\nu-\frac{1}{2}$ is an integer $u$ is, up to a multiplicative constant, the product of $(\sin\theta)^{\nu+1/2}$ and an ultraspherical polynomial in $\cos\theta$, and its zeros are symmetric with respect to the equator. In this case $\beta$ is either zero or $\pi/2$ and the inequalities for $\tau$ are not needed, the argument being then the same as that in~\cite[\S 6.3 (2)]{szeg}, but with a different variable -- there it is $\theta$ itself, which restricts the parameter to $\nu<\frac{1}{2}$. As far as we are aware, for other values of the parameters the result is new.
\end{remark}

%=====================================================================
\section{One radial level, and the two-dimensional case}\label{sec:level}
%=====================================================================

The next step consists in writing the counting function as a sum over the radial levels, and in comparing the contribution of each level with an integral. We assume throughout that $t\leq\pi/2$ and fix $\lambda>0$, with $E$ and $V$ as above. Let $G:=g_E(0)=\sqrt{E}\,t/\pi$, and denote by $y:[0,G]\to[0,V]$ the inverse function of $g_E$. By the properties of $g_E$ given in the previous section $y$ is convex and decreasing, $y(G)=0$ and $y'\leq -2$. We extend it by zero to the points larger than $G$ and define
\[
 K := \left\lfloor G+\fr{1}{4}\right\rfloor \;\;\mbox{ and }\;\; y_j := y\left(j-\fr{1}{4}\right), \;\; j=1,\dots,K.
\]
By Theorem~\ref{phasebound}, $n_\nu(E)$ is at most the number of integers $j$ in $\{1,\dots,K\}$ for which $g_E(\nu)\geq j-\frac{1}{4}$, that is, for which $\nu\leq y_j$. From~\eqref{countsum} we thus have
\begin{equation}\label{levels}
 N_{C_t}(\lambda) \leq \dsum_{j=1}^K D_n(L_j), \;\;\mbox{ where } L_j := \left\lfloor y_j-\fr{n-2}{2}\right\rfloor.
\end{equation}

\begin{lemma}\label{onelevel}
Let $\chi:\R\to[0,+\infty)$ be a non-decreasing and convex function which vanishes on $(-\infty,0]$. Then, for $j=1,\dots,K$,
\[
 2\dint_{j-1}^{j}\chi(y(s))\,\dd s \geq \dint_{-1}^{1}\chi\left(y_j+\fr{1}{2}+x\right)\dx.
\]
\end{lemma}

\begin{proof}
Let $\gamma:=-y'(j-\frac{1}{4})\geq 2$ (if $j-\frac{1}{4}=G$ we take the derivative from the left). By convexity the graph of $y$ lies above its tangent at $j-\frac{1}{4}$, and this remains true for the points larger than $G$, where $y$ vanishes and the tangent is not positive. Since $\chi$ is non-decreasing and convex, for $-\frac{3}{4}\leq s\leq\frac{1}{4}$ we have
\[
 \begin{array}{lll}
  \ds \chi\left(y\left(j-\fr{1}{4}+s\right)\right) & \geq & \chi(y_j-\gamma s)\eqskip
  & \geq & \chi(y_j-2s) - (\gamma-2)\,s\,\chi'(y_j-2s)\eqskip
  & \geq & \chi(y_j-2s) - (\gamma-2)\,s\,\chi'(y_j),
 \end{array}
\]
where $\chi'$ denotes the right derivative of $\chi$, which is non-negative and non-decreasing. As the integral of $-s$ over $[-\frac{3}{4},\frac{1}{4}]$ equals $\frac{1}{4}$, integrating the above inequality yields
\[
 2\dint_{j-1}^{j}\chi(y(s))\,\dd s \geq 2\dint_{-3/4}^{1/4}\chi(y_j-2s)\,\dd s = \dint_{-1}^{1}\chi\left(y_j+\fr{1}{2}+x\right)\dx,
\]
as desired.
\end{proof}

In dimension two $\nu_\ell=\ell$ and $D_2(L)=2L+1$, and it is sufficient to take $\chi(z)=[z]_+$, for which the lemma gives
\begin{equation}\label{linear}
 2\dint_{j-1}^{j}y(s)\,\dd s \geq 2y_j+1.
\end{equation}
Adding these inequalities is not enough to prove~\eqref{polyacount}, since
\begin{equation}\label{area}
 2\dint_0^G y(s)\,\dd s = 2\dint_0^V g_E(\nu)\,\dd\nu = \fr{1-\cos t}{2}\,E = W(C_t,\lambda) + \fr{1-\cos t}{8},
\end{equation}
where the second equality follows by inserting~\eqref{phase} and changing the order of integration. In order to compensate for the last term, which is due to the difference between $E$ and $\lambda$, we need to be more careful with the last level.

\begin{proposition}\label{twodim}
Let $C_t\subset\Sp^2$ with $0<t\leq\pi/2$. Then, for every $\lambda\geq\lambda_1(C_t)$,
\[
 N_{C_t}(\lambda) \leq W(C_t,\lambda) - \fr{\cos t}{8}.
\]
In particular, $C_t$ satisfies~\eqref{polya} for all $k$, and the inequality is strict when $t<\pi/2$.
\end{proposition}

\begin{proof}
Since $N_{C_t}(\lambda)\geq 1$ we have $K\geq 1$. Let $x:=y_K$ and $\gamma:=-y'(K-\frac{1}{4})\geq 2$. The tangent to the graph of $y$ at $K-\frac{1}{4}$, the vertical line through $K-1$ and the horizontal axis form a triangle of area $\frac{1}{2\gamma}(x+\frac{3\gamma}{4})^2$ which, by convexity, lies below the graph of $y$ on $[K-1,G]$. Hence
\[
 2\dint_{K-1}^{G}y(s)\,\dd s \geq \fr{1}{\gamma}\left(x+\fr{3\gamma}{4}\right)^2 = \fr{x^2}{\gamma} + \fr{3x}{2} + \fr{9\gamma}{16}.
\]
We claim that the right-hand side is not smaller than $2\lfloor x\rfloor+\frac{9}{8}$. This is clear when $x<1$, as $\gamma\geq 2$. When $x>\frac{3}{2}$ the sum of the first and last terms is at least $\frac{3x}{2}$ by the arithmetic-geometric mean inequality, and $3x\geq 2x+\frac{3}{2}$. Finally, when $1\leq x\leq\frac{3}{2}$ the expression is increasing in $\gamma$ for $\gamma\geq\frac{4x}{3}$, and hence for $\gamma\geq 2$, so that it is at least $\frac{x^2}{2}+\frac{3x}{2}+\frac{9}{8}\geq 2x+\frac{9}{8}$. Using~\eqref{linear} for the remaining levels, it follows from~\eqref{levels} and~\eqref{area} that
\[
 N_{C_t}(\lambda) \leq \dsum_{j=1}^K\left(2\lfloor y_j\rfloor+1\right) \leq 2\dint_0^G y(s)\,\dd s - \fr{1}{8} = W(C_t,\lambda) - \fr{\cos t}{8}.
\]
\end{proof}

The constant $\frac{1}{8}$ in the proof is optimal, as for the hemisphere the first and last terms coincide whenever $\lambda$ is an eigenvalue. Without this constant, the second inequality in the last display is the bound for the number of lattice points below the graph of a convex function given in~\cite[Theorem~5.1]{flps1}, applied to $g_E$. Since only the properties of $y$ stated at the beginning of this section were used, the above argument gives another proof of that result. When the angular variable is restricted to an interval, on the other hand, there is no need for such care, and we obtain the analogue on the sphere of the result for planar sectors in~\cite[Theorem~1.12]{flps1}.

\begin{proposition}\label{sectors}
Let $0<t\leq\pi/2$ and $0<\alpha\leq 2\pi$, and denote by $S$ the circular sector of $\Sp^2$ with radius $t$ and opening angle $\alpha$. Then $\lambda_k(S)>P_k(S)$ for all $k\geq 1$.
\end{proposition}

\begin{proof}
Separating variables as before we are led to~\eqref{radial}, now with $\nu=m\pi/\alpha$, $m=1,2,\dots$, and with each of these values having multiplicity one. The number of positive integers $m$ for which $m\pi/\alpha\leq y_j$ is at most $\alpha y_j/\pi$, and from~\eqref{linear} and~\eqref{area} we thus have
\[
 N_S(\lambda) \leq \fr{\alpha}{\pi}\dsum_{j=1}^K y_j \leq \fr{\alpha}{\pi}\left(\dint_0^G y(s)\,\dd s - \fr{K}{2}\right) = W(S,\lambda) + \fr{\alpha}{\pi}\left(\fr{1-\cos t}{16}-\fr{K}{2}\right),
\]
since $|S|=\alpha(1-\cos t)$. If $N_S(\lambda)\geq 1$, then $K\geq 1$ and the last term is negative, which proves the result.
\end{proof}

%=====================================================================
\section{Dimension three and higher}\label{sec:higher}
%=====================================================================

The purpose of this section is to prove Theorem~\ref{thmphase} and, from it, the first part of Theorem~\ref{thmall}. We shall bound the multiplicities by integrals of a convex function, chosen in such a way that Lemma~\ref{onelevel} may be applied to each radial level and that the sum over all levels becomes an integral over phase space which can be computed explicitly.

\begin{proof}[Proof of Theorem~\ref{thmphase}]
We consider first the case of the sphere, where $B_R=C_t$ with $t=R$ and $r=\theta$. Let $b_n:=\frac{n-1}{2\sqrt{3}}$ and define
\[
 \chi(z) := \left\{
 \begin{array}{ll}
  \fr{1}{(n-1)!}\left(z^2-b_n^2\right)^{(n-1)/2}, & z>b_n,\eqskip
  0, & z\leq b_n.
 \end{array}
 \right.
\]
Since $\frac{n-1}{2}\geq 1$, this function is non-decreasing and convex on $\R$. We first show that, for every integer $L$,
\begin{equation}\label{multbound}
 D_n(L) \leq \dint_{-1}^{1}\chi\left(L+\fr{n-1}{2}+x\right)\dx.
\end{equation}
This is clear if $L$ is negative, as $D_n(L)$ then vanishes. In order to prove it for the remaining values, let $k$ be a non-negative integer and write $z_k:=k+\frac{n}{2}$. The $n-1$ numbers $k+1,\dots,k+n-1$ are placed symmetrically with respect to $z_k$, and the average of the squares of their distances to $z_k$ is $\frac{n(n-2)}{12}$. Multiplying each of these numbers by its reflection in $z_k$ and using the inequality between the arithmetic and geometric means, we obtain
\[
 \left[(n-1)!\dbinom{k+n-1}{n-1}\right]^2 = \prod_{i=1}^{n-1}\left[z_k^2-\left(i-\fr{n}{2}\right)^2\right] \leq \left[z_k^2-\fr{n(n-2)}{12}\right]^{n-1},
\]
while Jensen's inequality yields
\[
 \begin{array}{lll}
  \ds (n-1)!\dint_{z_k-1/2}^{z_k+1/2}\chi(z)\,\dd z & \geq & \ds \left[\dint_{z_k-1/2}^{z_k+1/2}\left(z^2-b_n^2\right)\dd z\right]^{(n-1)/2}\eqskip
  & = & \ds \left[z_k^2+\fr{1}{12}-\fr{(n-1)^2}{12}\right]^{(n-1)/2} = \left[z_k^2-\fr{n(n-2)}{12}\right]^{(n-1)/2}.
 \end{array}
\]
Hence $\binom{k+n-1}{n-1}$ is not larger than the integral of $\chi$ over the interval of length one centred at $k+\frac{n}{2}$, which is trivially true also for $k=-1$. By~\eqref{multiplicity}, $D_n(L)$ is the sum of the two binomial coefficients corresponding to $k=L$ and $k=L-1$, and~\eqref{multbound} follows.

By the definition of $L_j$ we have $L_j+\frac{n-1}{2}\leq y_j+\frac{1}{2}$, and from~\eqref{levels}, \eqref{multbound} and Lemma~\ref{onelevel} we thus obtain
\[
 N_{C_t}(\lambda) \leq 2\dsum_{j=1}^K\dint_{j-1}^{j}\chi(y(s))\,\dd s \leq 2\dint_0^G\chi(y(s))\,\dd s = 2\dint_0^V\chi'(\nu)\,g_E(\nu)\,\dd\nu.
\]
Inserting~\eqref{phase}, changing the order of integration, and writing $\nu^2=b_n^2+(E\sin^2\theta-b_n^2)x$ for those values of $\theta$ for which $E\sin^2\theta>b_n^2$, we see that the last expression equals
\begin{equation}\label{betaintegral}
 \begin{array}{l}
  \fr{2}{\pi}\dint_0^t\dint_0^{\sqrt{E}\sin\theta}\chi'(\nu)\left[E-\fr{\nu^2}{\sin^2\theta}\right]^{1/2}\dd\nu\,\dd\theta\eqskip
  \hspace*{2cm} = \fr{B\left(\frac{n-1}{2},\frac{3}{2}\right)}{\pi\,(n-2)!}\dint_0^t\left[E-\fr{b_n^2}{\sin^2\theta}\right]_+^{n/2}\sin^{n-1}\theta\,\dd\theta.
 \end{array}
\end{equation}
By the duplication formula for the Gamma function, the constant multiplying the last integral is $c_n|\Sp^{n-1}|$, and replacing $E$ and $b_n$ by their values we obtain~\eqref{phasespace}.

For the other two cases we proceed in the same way, but now with $E=\lambda+\kappa\frac{(n-1)^2}{4}$ and
\[
 g_E(\nu) = \fr{1}{\pi}\dint_0^R\left[E-\fr{\nu^2}{s_\kappa(r)^2}\right]_+^{1/2}\dd r, \;\; g_E'(\nu) = -\fr{1}{\pi}\arccos\left(\fr{\nu\,s_\kappa'(R)}{s_\kappa(R)\sqrt{E-\kappa\nu^2}}\right),
\]
so that $g_E$ is again convex and decreasing, with derivative in $[-\frac{1}{2},0]$. The bound in Theorem~\ref{phasebound} is now that in~\cite[Proposition~3.1]{flps1} when $\kappa=0$, and in~\cite[Proposition~3.1]{dazh} when $\kappa=-1$, and the rest of the proof does not change (note that in the latter case there are no eigenvalues with $E\leq 0$).
\end{proof}

If $b_n$ is replaced by zero in the definition of $\chi$, the above argument gives
\[
 \dsum_{j=1}^K D_n(L_j) \leq \fr{2}{(n-2)!}\dint_0^V\nu^{n-2}g_E(\nu)\,\dd\nu,
\]
which, for Euclidean balls, is the inequality proved in~\cite[Section~7]{flps1} and, for general convex functions with derivative in $[-\frac{1}{2},0]$, is~\cite[Theorem~2.2]{dazh}. The correction in~\eqref{phasespace} which does not depend on the curvature is thus due to the constant $b_n$ in~\eqref{multbound}.

\begin{proof}[Proof of Theorem~\ref{thmall} {\rm (i)}]
When $n=2$ this is contained in Proposition~\ref{twodim}. When $n\geq 3$ and $t\leq t_c$, we have $\sin^2 r<\frac{1}{3}$ in the interior of $C_t$. The expression in square brackets in~\eqref{phasespace} is thus smaller than $\lambda$, from which it follows that $N_{C_t}(\lambda)<W(C_t,\lambda)$ for all positive $\lambda$.
\end{proof}

We may use~\eqref{phasespace} to go beyond $t_c$ in each fixed dimension, for which it is sufficient to consider one value of $\lambda$.

\begin{proposition}\label{criterion}
Let $n\geq 3$ and $0<t\leq\pi/2$. If the right-hand side of~\eqref{phasespace} for $C_t$ is not larger than one when $\lambda=P_1(C_t)$, then all geodesic balls of radius at most $t$ satisfy~\eqref{polya} for all $k$. In particular, $t^*(n)>t_c$.
\end{proposition}

\begin{proof}
Write the right-hand side of~\eqref{phasespace} as $\rho(1/\lambda)W(C_t,\lambda)$, where
\[
 \rho(\varepsilon) := \fr{1}{|C_t|}\dint_{C_t}\left[1+\varepsilon\,\fr{(n-1)^2}{12}\left(3-\fr{1}{\sin^2 r}\right)\right]_+^{n/2}\dd v.
\]
This is a convex function of $\varepsilon$ with $\rho(0)=1$ and, as $W(C_t,P_1(C_t))=1$, the hypothesis is that $\rho(1/P_1(C_t))\leq 1$. Hence $\rho\leq 1$ on $[0,1/P_1(C_t)]$ and $N_{C_t}(\lambda)\leq W(C_t,\lambda)$ for all $\lambda\geq P_1(C_t)$. On the other hand, the right-hand side of~\eqref{phasespace} is non-decreasing in $\lambda$, and strictly increasing where it is positive. For $\lambda<P_1(C_t)$ it is thus smaller than one, and $N_{C_t}(\lambda)=0$. If $s<t$, then $P_1(C_s)>P_1(C_t)$ and, since the integrand in the definition of $\rho$ is non-decreasing in $r$, the function corresponding to $C_s$ is not larger than that corresponding to $C_t$. The hypothesis is thus also satisfied by $C_s$. We have seen above that the inequality $\rho(1/P_1(C_t))<1$ is satisfied when $t=t_c$ and, by continuity, this will still be the case for $t$ in some interval $[t_c,t_c+\eta)$ with $\eta>0$, which proves the last statement.
\end{proof}

The bound~\eqref{phasespace} is quite accurate. On the hemisphere of $\Sp^3$, for instance, and for $\lambda=d(d+2)$, where $d$ is a positive integer, the left-hand side is $N=\frac{1}{6}d(d+1)(d+2)$, while the right-hand side is equal to $N+\frac{1}{9\sqrt{3}}$. It is tempting to consider the possibility that the same bound also holds when $n=2$. However, this will not be the case in general, as may be seen from the fact that on the hemisphere of $\Sp^2$, and for $\lambda=d(d+1)$, the difference between the right-hand side and the left-hand side behaves like $-\frac{1}{24}\ln d$ as $d\to+\infty$.

%=====================================================================
\section{The first eigenvalue}\label{sec:first}
%=====================================================================

In the case of the first eigenvalue it is possible to compare balls of different radii, and to show that P\'olya's inequality is satisfied up to a certain radius and fails from then on. In what follows we write
\[
 I_n(t) := \dint_0^t\sin^{n-1}\theta\,\dd\theta \;\;\mbox{ and }\;\; f_n(t) := \fr{I_n(t)}{I_n(\pi/2)} = \fr{2|C_t|}{|\Sp^n|}.
\]
Since $c_n|\Sp^n|=2/n!$, we have
\begin{equation}\label{weylball}
 W(C_t,\lambda) = \fr{f_n(t)}{n!}\,\lambda^{n/2} \;\;\mbox{ and }\;\; P_k(C_t) = \left(\fr{n!\,k}{f_n(t)}\right)^{2/n}.
\end{equation}

\begin{proposition}\label{monotone}
For every $n\geq 2$ the function $t\mapsto\lambda_1(C_t)/P_1(C_t)$ is strictly decreasing on $(0,\pi)$ and takes the value one at a unique point, which is $t_1(n)$. We have $t_1(2)=\pi/2$ and $t_c<t_1(n)<\pi/2$ for $n\geq 3$.
\end{proposition}

\begin{proof}
We have to show that $\lambda_1(C_t)|C_t|^{2/n}$ is strictly decreasing. Let $0<s<t<\pi$ and $c:=|C_s|/|C_t|$, and let $T:[0,t]\to[0,s]$ be the function for which $|C_{T(r)}|=c|C_r|$. Denoting by $A(r)$ the $(n-1)-$dimensional measure of the boundary of $C_r$ we have $T'(r)=cA(r)/A(T(r))$. The quotient $A(r)^n/|C_r|^{n-1}$ is strictly decreasing, since
\[
 \sin^n r = n\dint_0^r\sin^{n-1}\theta\cos\theta\,\dd\theta > n\cos r\dint_0^r\sin^{n-1}\theta\,\dd\theta
\]
implies that the derivative of its logarithm is negative. As $T(r)<r$, we thus have $A(T(r))^n>c^{n-1}A(r)^n$, and hence $T'(r)<c^{1/n}$. Let now $\phi=\phi(r)$ be a first eigenfunction of $C_s$. Using $\phi(T(r))$ as a test function on $C_t$, and since the map with radial part $T$ multiplies volumes by the constant $c$, we obtain
\[
 \lambda_1(C_t) \leq \fr{\dint_{C_t}\phi'(T(r))^2\,T'(r)^2\,\dd v}{\dint_{C_t}\phi(T(r))^2\,\dd v} < c^{2/n}\,\fr{\dint_{C_s}\phi'(r)^2\,\dd v}{\dint_{C_s}\phi(r)^2\,\dd v} = c^{2/n}\lambda_1(C_s),
\]
as desired. By Theorem~\ref{thmall}~(i) the quotient $\lambda_1(C_t)/P_1(C_t)$ is larger than one for $t\leq t_c$, while it converges to zero as $t$ approaches $\pi$, since in this case $\lambda_1(C_t)$ converges to zero~\cite[Theorem~5.1]{bofr} and the volume remains bounded. It thus takes the value one exactly once, and the remaining statements follow from~\eqref{hemisphere} with $d=1$.
\end{proof}

The monotonicity in Proposition~\ref{monotone} may also be found in~\cite[Section~1]{harm}, where it follows from the fact that both $|C_t|/t^n$ and $\lambda_1(C_t)t^2$ are strictly decreasing, the latter being~\cite[Theorem~3 and Remark~(3)]{lala} -- see Remark~(4) there for earlier proofs of this fact. We believe the above proof to be more direct.

\begin{remark}\label{higher}
It was conjectured in~\cite[Conjecture~1.5]{harm} that $\lambda_k(C_t)/P_k(C_t)$ is decreasing also when $k$ is larger than one. This turns out not to be true in general. When $n=2$, for instance, $\lambda_{11}(C_t)|C_t|$ converges to $\pi j_{4,1}^2\approx 180.90$ as $t$ goes to zero, where $j_{\nu,1}$ denotes the first positive zero of the Bessel function $J_\nu$, while for the hemisphere it equals $60\pi\approx 188.50$. The eigenfunctions responsible for this are again whispering gallery modes, and the same happens in every dimension for infinitely many values of $k$. To see this, we expand the potential in~\eqref{radial} and the volume of $C_t$ around zero to obtain
\[
 \lambda_{\ell,1}(C_t)\left(\fr{|C_t|}{\omega_n}\right)^{2/n} = j_{\nu,1}^2 + \left[\fr{4\nu^2-1}{12}-\fr{(n-1)^2}{4}-\fr{(n-1)\,j_{\nu,1}^2}{3(n+2)}\right]t^2 + \bo(t^4) \;\mbox{ as } t\to 0^+,
\]
where $\nu=\nu_\ell$. For the eigenvalue on its own this yields the first two terms $j_{\nu,1}^2/t^2$ and $\frac{1}{3}\ell(\ell+n-2)-\frac{1}{6}n(n-1)$, which may also be obtained from the bounds in~\cite[Theorem~3.1]{berg}. Note that the second of these is only equal to the value given for all eigenvalues in~\cite[(36), p.~318]{chav}, namely, minus one sixth of the scalar curvature, when $\ell$ is zero, as the contribution of the angular variables is of the same order. Since $j_{\nu,1}/\nu$ converges to one as $\nu$ goes to infinity, the coefficient of $t^2$ in the above expansion is positive for all sufficiently large $\ell$. If $k$ is now the number of eigenvalues of $\B^n$ which are not larger than $j_{\nu,1}^2$, then $\lambda_k(C_t)\geq\lambda_{\ell,1}(C_t)$ for small $t$, and thus $\lambda_k(C_t)/P_k(C_t)$ is larger than its limit as $t$ goes to zero. The argument used for the first eigenvalue does not, therefore, extend to all $k$, and it is for this reason that the critical radii were defined in~\eqref{critical} by means of a supremum.
\end{remark}

%=====================================================================
\section{High dimensions}\label{sec:high}
%=====================================================================

In this section we prove Theorem~\ref{thmfixed} and, as a consequence of its second part, that the constant in Theorem~\ref{thmall} is optimal. For this elementary bounds are sufficient. If $\nu=\nu_\ell\geq\frac{1}{2}$ and $0<h<t\leq\pi/2$, then
\begin{equation}\label{elementary}
 \fr{\nu^2-\frac{1}{4}}{\sin^2 t} \leq \lambda_{\ell,1}(C_t)+\fr{(n-1)^2}{4} \leq \fr{\nu^2-\frac{1}{4}}{\sin^2(t-h)}+\fr{\pi^2}{h^2},
\end{equation}
where the lower bound is the minimum of the potential in~\eqref{radial}, while to obtain the upper bound we restrict the problem to the interval $(t-h,t)$. Furthermore, since $\cos t\leq\cos\theta\leq 1$ for $0\leq\theta\leq t$, we have $\frac{1}{n}\sin^n t\leq I_n(t)\leq\frac{1}{n\cos t}\sin^n t$ and $\frac{1}{n}\leq I_n(\pi/2)\leq\frac{\pi}{2}$, yielding
\begin{equation}\label{volume}
 \fr{2}{\pi n}\sin^n t \leq f_n(t) \leq \fr{\sin^n t}{\cos t}, \;\;(0<t<\pi/2).
\end{equation}

\begin{proof}[Proof of Theorem~\ref{thmfixed}]
By~\eqref{weylball} and~\eqref{volume}, for every $k\geq 1$ we have
\[
 \left(n!\,k\cos t\right)^{2/n} \leq P_k(C_t)\sin^2 t \leq \left(\fr{\pi n\,n!\,k}{2}\right)^{2/n},
\]
and Stirling's formula yields
\begin{equation}\label{polyalarge}
 P_k(C_t)\sin^2 t = \fr{n^2}{e^2}\,k^{2/n}\left(1+\so(1)\right) \;\mbox{ as } n\to+\infty,
\end{equation}
uniformly in $k$ and in $t\in(0,T]$, for each $T<\pi/2$. On the other hand, if $\ell/n$ converges to $\xi\geq 0$ then $\nu_\ell/n$ converges to $\xi+\frac{1}{2}$ and, taking $h=n^{-1/2}$ in~\eqref{elementary}, we obtain
\begin{equation}\label{eigenlarge}
 \lambda_{\ell,1}(C_t)\sin^2 t = \fr{n^2}{4}\left[(2\xi+1)^2-\sin^2 t+\so(1)\right] \;\mbox{ as } n\to+\infty.
\end{equation}

If $k$ is fixed and $n\geq k-1$, then $k\leq D_n(1)$ and thus $\lambda_{0,1}(C_t)\leq\lambda_k(C_t)\leq\lambda_{1,1}(C_t)$. The second limit in~\eqref{fixedk} now follows from~\eqref{polyalarge} and from~\eqref{eigenlarge} with $\xi=0$. For $t>\arccos(2/e)$ this limit is smaller than one, and hence $t_k(n)\leq t$ for all sufficiently large $n$. Let now $T<\arccos(2/e)$. By the lower bound in~\eqref{elementary} with $\ell=0$,
\[
 \lambda_k(C_t)\sin^2 t \geq \fr{(n-1)^2}{4}\cos^2 t - \fr{n-1}{2} \geq \fr{(n-1)^2}{4}\cos^2 T - \fr{n-1}{2}, \;\;(0<t\leq T),
\]
and, since $\frac{e}{2}\cos T>1$, it follows from~\eqref{polyalarge} that for $n$ sufficiently large $\lambda_k(C_t)>P_k(C_t)$ for all $t\in(0,T]$. Hence $t_k(n)\geq T$, which proves the first limit in~\eqref{fixedk}.

In the case of part~(ii), \eqref{multiplicity} implies that $D_n(\ell)$ is between $\binom{\ell+n-1}{n-1}$ and twice this number and, using again Stirling's formula, we have
\[
 \lim_{n\to+\infty}D_n(\ell)^{2/n} = \fr{(1+\xi)^{2\xi+2}}{\xi^{2\xi}}.
\]
Combining this with~\eqref{polyalarge} and~\eqref{eigenlarge} we obtain~\eqref{gallery}.
\end{proof}

\begin{proof}[Proof of Theorem~\ref{thmall} {\rm (ii)}]
If $t\geq\pi/2$ and $n\geq 3$, then~\eqref{polya} fails for $k=1$ by Proposition~\ref{monotone}. Let thus $t\in(t_c,\pi/2)$ be fixed, and denote by $F(\xi)$ the right-hand side of~\eqref{gallery}. Writing $z=\xi+\frac{1}{2}$ and expanding the logarithms in powers of $1/(2z)$, which is smaller than one, we have
\[
 \begin{array}{lll}
  \ln F(\xi) & = & \ds 2 + \ln\left(z^2-\fr{\sin^2 t}{4}\right) + (2z-1)\ln\left(z-\fr{1}{2}\right) - (2z+1)\ln\left(z+\fr{1}{2}\right)\eqskip
  & = & \ds \dsum_{m=1}^{\infty}\fr{1-(2m+1)\sin^{2m}t}{m(2m+1)}\,(2z)^{-2m}.
 \end{array}
\]
The first term in the series is $(1-3\sin^2 t)/(12z^2)$, and thus $F(\xi)$ converges to one as $\xi$ goes to infinity and, since $3\sin^2 t>1$, it does so from below. When $t\leq t_c$, on the other hand, the first term is not negative and all the others are positive, as $(2m+1)3^{-m}<1$ for $m\geq 2$, so that $F(\xi)>1$ for all $\xi>0$. Returning to the case where $t>t_c$, let $\xi$ be such that $F(\xi)<1$, and write $\ell=\lfloor\xi n\rfloor$ and $k=D_n(\ell)$. As $\lambda_{\ell',1}(C_t)\leq\lambda_{\ell,1}(C_t)$ for all $\ell'\leq\ell$, we have $\lambda_k(C_t)\leq\lambda_{\ell,1}(C_t)$ and, by Theorem~\ref{thmfixed}~(ii), this is smaller than $P_k(C_t)$ for all sufficiently large $n$, concluding the proof of~(ii). By this and Proposition~\ref{criterion}, together with Proposition~\ref{twodim} when $n=2$, we then have $t^*(n)>t_c$ for all $n\geq 2$ and $t^*(n)\to t_c$ as $n\to+\infty$.
\end{proof}

\begin{remark}\label{averages}
The failure of~\eqref{polya} for radii larger than $t_c$ is not due to isolated eigenvalues. If $t\in(t_c,\pi/2)$ and $k$ is as in the above proof, then the first $k$ eigenvalues of $C_t$ are all smaller than $\rho P_k(C_t)$ for $n$ sufficiently large, where $\rho<1$ does not depend on $n$. Their average is thus smaller than $\frac{n}{n+2}P_k(C_t)$ for large $n$. In other words, the inequality of Berezin and of Li and Yau~\cite{bere,liya}, which is satisfied by all bounded domains in Euclidean space, also fails in this case, while for $t\geq\pi/2$ it is sufficient to consider the first eigenvalue, provided that $n\geq 6$. For the hemisphere this was observed in~\cite{blps}, where it is also shown that the inequality does hold when $n\leq 5$, and that it holds for all domains in $\Sp^n$ once a suitable constant is added to the eigenvalues. Since this inequality holds whenever~\eqref{polya} is satisfied for all $k$, the largest radius which may be used in all dimensions is again $t_c$.
\end{remark}

%=====================================================================
\section{Proof of Theorem~\ref{thmlow}}\label{sec:low}
%=====================================================================

When $n=2$ Theorem~\ref{thmlow} follows from Propositions~\ref{twodim} and~\ref{monotone}, and we begin by considering $n$ between three and fifteen. By Proposition~\ref{monotone} inequality~\eqref{polya} fails for $k=1$ if $t>t_1(n)$, while by Theorem~\ref{thmall} it holds for all $k$ if $t\leq t_c$, and we thus have to show that it also holds for $t_c<t\leq t_1(n)$. We shall first prove a condition which ensures that this is the case for all large energies, and which has to be verified at one energy only. The remaining eigenvalues may then be dealt with by means of a finite number of inequalities.

In order to separate the dependence on the energy and on the radius, for $x\in[0,1]$ and positive integers $m$ we define
\[
 \alpha_t(x) := \fr{1}{\pi}\arccos\left(\fr{x\cos t}{\sqrt{1-x^2\sin^2 t}}\right), \;\; G_t(x) := \dint_x^1\alpha_t(z)\,\dd z, \;\; A_m(t) := \dint_0^1 x^{m-1}\alpha_t(x)\dx.
\]
From~\eqref{closedform} we have $g_E'(\nu)=-\alpha_t(\nu/V)$ and $g_E(\nu)=V\,G_t(\nu/V)$, where $G_t$ is taken to be zero for arguments larger than one. In particular, $G_t(0)=t/(\pi\sin t)>\frac{1}{\pi}$. It is not difficult to see that $\alpha_t(x)$ is increasing in $t$, and so are thus $G_t(x)$ and $A_m(t)$. Furthermore, the computation in~\eqref{betaintegral} with $b_n$ replaced by zero gives
\begin{equation}\label{weylscaled}
 A_m(t) = \fr{I_m(t)}{2m\,I_m(\pi/2)\sin^m t}, \;\; W(C_t,\lambda) = \fr{2V^n}{(n-1)!}\,A_n(t)\left(1-\fr{(n-1)^2\sin^2 t}{4V^2}\right)^{n/2}.
\end{equation}

\begin{proposition}\label{largeenergies}
Let $n\geq 3$, $0<t<\pi/2$ and $0<h<\frac{1}{2}$, and let $x_h(t)\in(0,1)$ be defined by $G_t(x_h(t))=h/2$. If
\begin{equation}\label{tail}
 \begin{array}{lll}
  \ds \fr{1}{2}\,x_h(t)^{n-1} & > & \ds (n-1)A_{n-1}(t) + \fr{n(n-1)^2\sin^2 t}{2}\,A_n(t)\,h\eqskip
  & & \ds \hspace*{1cm} + \dsum_{i=2}^{n-1}\dbinom{n-1}{i}A_{n-i}(t)\,h^{i-1} + \fr{h^{n-1}}{2n},
 \end{array}
\end{equation}
then $N_{C_t}(\lambda)<W(C_t,\lambda)$ for all $\lambda$ for which $V=\sqrt{E}\sin t\geq\frac{1}{2h}$.
\end{proposition}

\begin{proof}
Since $x_h(t)$ is decreasing in $h$, if~\eqref{tail} is satisfied for some $h$ then it is also satisfied for all smaller values, and it is thus sufficient to consider the case where $V=\frac{1}{2h}$. We may also assume that $K\geq 1$, as otherwise $N_{C_t}(\lambda)$ vanishes. By the arithmetic-geometric mean inequality
\[
 D_n(L) = \fr{2L+n-1}{(n-1)!}\prod_{i=1}^{n-2}(L+i) \leq \fr{2}{(n-1)!}\left(L+\fr{n-1}{2}\right)^{n-1},
\]
and from~\eqref{levels} we thus obtain
\[
 N_{C_t}(\lambda) \leq \fr{2}{(n-1)!}\dsum_{j=1}^K F\left(j-\fr{1}{4}\right), \;\;\mbox{ with } F(s) := \left[y(s)+\fr{1}{2}\right]_+^{n-1},
\]
where, for $s>G$, we now extend $y$ by $-2(s-G)$. This extension is still convex, and so is $F$, which implies that $F(j-\frac{1}{4})$ is not larger than the integral of $F$ over $[j-\frac{3}{4},j+\frac{1}{4}]$. Hence
\[
 \begin{array}{lll}
  \ds \fr{(n-1)!}{2}N_{C_t}(\lambda) & \leq & \ds \dint_{1/4}^{+\infty}F(s)\,\dd s\eqskip
  & = & \ds \dint_0^{y(1/4)}\left(\nu+\fr{1}{2}\right)^{n-1}\alpha_t\left(\fr{\nu}{V}\right)\dd\nu + \dint_0^{1/4}\left(\fr{1}{2}-2s\right)^{n-1}\dd s\eqskip
  & = & \ds V^n\left[\dint_0^{x_h(t)}(x+h)^{n-1}\alpha_t(x)\dx + \fr{h^n}{2n}\right],
 \end{array}
\]
since $y(\frac{1}{4})=V x_h(t)$. Expanding the binomial and using
\[
 \dint_{x_h(t)}^1 x^{n-1}\alpha_t(x)\dx \geq x_h(t)^{n-1}G_t(x_h(t)) = \fr{h}{2}\,x_h(t)^{n-1},
\]
we see that the expression in square brackets is at most
\[
 A_n(t) - \fr{h}{2}\,x_h(t)^{n-1} + \dsum_{i=1}^{n-1}\dbinom{n-1}{i}A_{n-i}(t)\,h^i + \fr{h^n}{2n},
\]
while~\eqref{weylscaled} and Bernoulli's inequality yield
\[
 \fr{(n-1)!}{2V^n}\,W(C_t,\lambda) \geq A_n(t)\left(1-\fr{n(n-1)^2\sin^2 t}{2}\,h^2\right).
\]
This lower bound is larger than the previous expression precisely when~\eqref{tail} is satisfied.
\end{proof}

\begin{proof}[Proof of Theorem~\ref{thmlow}]
Let $3\leq n\leq 15$ and $t_c<t\leq t_1(n)$, and define $V_n:=5n+20$. Denote by $\lambda_{\ell,j}(C_t)$ the $j^{\rm th}$ eigenvalue corresponding to spherical harmonics of degree $\ell$. Since $N_{C_t}(\lambda)$ vanishes for $\lambda<\lambda_1(C_t)$, it is sufficient to consider the remaining values of $\lambda$, which we divide into four sets. In the last three of these we will use the fact that all the quantities which appear are monotone in $t$, so that an inequality may be verified for all $t$ in an interval $[a,b]$ by considering its end points only.

First, if $\lambda$ is smaller than all the eigenvalues except $\lambda_1(C_t)$, then $N_{C_t}(\lambda)=1\leq W(C_t,\lambda)$, by the definition of $t_1(n)$.

Secondly, assume that $\lambda\geq\lambda_{1,1}(C_t)$ but that $\lambda$ is smaller than all the $\lambda_{\ell,j}(C_t)$ for which either $\ell$ or $j$ is larger than one. Then $N_{C_t}(\lambda)=n+1$, and we have to show that
\begin{equation}\label{second}
 \lambda_{1,1}(C_t) \geq P_{n+1}(C_t).
\end{equation}
As both sides decrease with $t$, on an interval $[a,b]$ it is sufficient to prove that $\lambda_{1,1}(C_b)>P_{n+1}(C_a)$. This is the case if the function defined by~\eqref{ferrers} with $\nu=\frac{n}{2}$ and $\mu^2=P_{n+1}(C_a)+\frac{(n-1)^2}{4}$ is positive at $\theta=b$ and $g_{\mu^2}(\nu)<\frac{7}{4}$ for the ball of radius $b$ since, by Theorem~\ref{phasebound}, this function will then have at most one zero in $(0,b]$, and hence none.

Thirdly, let $\lambda$ be larger than or equal to some of the remaining eigenvalues $\lambda_{\ell,j}(C_t)$, with $V=\sqrt{E}\sin t\leq V_n$. By~\eqref{countsum} and Theorem~\ref{phasebound}, we have
\[
 N_{C_t}(\lambda) \leq M_t(V) := \dsum_{\ell=0}^\infty m_n(\ell)\left\lfloor V G_t\left(\fr{\nu_\ell}{V}\right)+\fr{1}{4}\right\rfloor,
\]
and $M_t(V)\geq n+2$, as $|g_E'|\leq\frac{1}{2}$ and either $g_E(\nu_\ell)\geq\frac{3}{4}$ for some $\ell\geq 2$ or $g_E(\nu_\ell)\geq\frac{7}{4}$ for some $\ell\geq 0$. The function $M_t(V)$ is non-decreasing both in $t$ and in $V$ and, by~\eqref{weylscaled}, for $t\in[a,b]$ we have
\[
 W(C_t,\lambda) \geq \fr{2V^n}{(n-1)!}\,A_n(a)\left(1-\fr{(n-1)^2\sin^2 b}{4V^2}\right)^{n/2},
\]
which is increasing in $V$ (note that, since $G_b(x)\leq\frac{1}{2}(1-x)$ for $x\in[0,1]$, $M_b(V)$ can only be positive if $V\geq\frac{n+1}{2}$, and so the expression in brackets is positive). It is thus sufficient to verify that this is larger than $M_b(V)$ at the points where $M_b$ is discontinuous, starting from the first for which $M_b(V)\geq n+2$ and up to $V_n$, and there are at most $1306$ such points for each $n$.

Finally, when $V\geq V_n$ we use Proposition~\ref{largeenergies} with $h=\frac{1}{2V_n}$. Since both sides of~\eqref{tail} are increasing in $t$, for $t\in[a,b]$ we only have to compare the left-hand side at $a$ with the right-hand side at $b$.

We divided the interval $[0.615,t_1(n)]$, whose left end point is smaller than $t_c$, into subintervals, the last of which extends slightly beyond $t_1(n)$, and verified the corresponding inequalities in each of them, using ball arithmetic~\cite{joha} with a precision of $128$ bits. The radii $t_1(n)$, rounded to eight decimal places, and the number of subintervals which were necessary in each of the last three cases are given in Table~\ref{tab:low}. The total number of these is $315$.

\begin{table}[htbp]
\centering
\caption{The critical radius $t^*(n)=t_1(n)$ for $3\leq n\leq 15$, in radians and in degrees, and the number of subintervals used in the proof of Theorem~\ref{thmlow} for the second eigenvalue, for the remaining eigenvalues with $V\leq V_n$, and for $V\geq V_n$.}
\label{tab:low}
\begin{tabular}{rrrrrrr}
\toprule
$n$ & $t_1(n)$ & degrees & $V_n$ & $\lambda_{1,1}$ & $V\leq V_n$ & $V\geq V_n$ \\
\midrule
$3$ & $1.45198032$ & $83.1923$ & $35$ & $22$ & $18$ & $4$ \\
$4$ & $1.37418043$ & $78.7347$ & $40$ & $14$ & $14$ & $3$ \\
$5$ & $1.31791411$ & $75.5109$ & $45$ & $14$ & $11$ & $2$ \\
$6$ & $1.27467382$ & $73.0334$ & $50$ & $13$ & $9$ & $2$ \\
$7$ & $1.24004525$ & $71.0494$ & $55$ & $13$ & $8$ & $1$ \\
$8$ & $1.21147108$ & $69.4122$ & $60$ & $12$ & $7$ & $1$ \\
$9$ & $1.18735056$ & $68.0302$ & $65$ & $12$ & $7$ & $1$ \\
$10$ & $1.16662222$ & $66.8425$ & $70$ & $13$ & $7$ & $1$ \\
$11$ & $1.14855001$ & $65.8071$ & $75$ & $14$ & $6$ & $1$ \\
$12$ & $1.13260492$ & $64.8935$ & $80$ & $13$ & $6$ & $1$ \\
$13$ & $1.11839540$ & $64.0793$ & $85$ & $14$ & $6$ & $1$ \\
$14$ & $1.10562447$ & $63.3476$ & $90$ & $14$ & $5$ & $1$ \\
$15$ & $1.09406216$ & $62.6851$ & $95$ & $17$ & $6$ & $1$ \\
\bottomrule
\end{tabular}
\end{table}

It remains to prove the last statement in the theorem. To do so, it is sufficient to show that when $n\geq 16$ we have $\lambda_{1,1}(C_t)<P_{n+1}(C_t)$ for $t=t_1(n)$ since, by continuity, \eqref{polya} will then fail for $k=n+1$ also for smaller radii which are close to $t_1(n)$. Let thus $t=t_1(n)$, write $\lambda:=\lambda_1(C_t)$ and let $u$ be an eigenfunction of~\eqref{radial} with $\ell=0$ and $E=\lambda+\frac{(n-1)^2}{4}$. Since $\nu_1^2-\frac{1}{4}=\frac{n+1}{n-3}\left(\nu_0^2-\frac{1}{4}\right)$ and $\frac{n+1}{n-3}>1$, the quadratic form of~\eqref{radial} with $\ell=1$ is not larger than $\frac{n+1}{n-3}$ times that with $\ell=0$. Using $u$ as a test function when $\ell=1$ we thus obtain
\[
 \lambda_{1,1}(C_t)+\fr{(n-1)^2}{4} \leq \fr{n+1}{n-3}\left(\lambda+\fr{(n-1)^2}{4}\right).
\]
On the other hand, by the definition of $t_1(n)$ and~\eqref{weylball}, $\lambda=P_1(C_t)>(n!)^{2/n}>\frac{n^2}{e^2}$, and thus
\[
 n\left[\fr{\lambda_{1,1}(C_t)}{\lambda}-1\right] \leq \fr{4n}{n-3}+\fr{n(n-1)^2}{(n-3)\lambda} < \fr{4n}{n-3}+\fr{e^2(n-1)^2}{n(n-3)}.
\]
The right-hand side is decreasing in $n$ and for $n\geq 310$ it is smaller than $2\ln(n+1)$ which, in turn, is not larger than $n[(n+1)^{2/n}-1]$. Since $P_{n+1}(C_t)=(n+1)^{2/n}\lambda$, this proves the desired inequality in this case. For each $n$ between $16$ and $309$ we determined, again using ball arithmetic, a radius $s$ which is smaller than $t_1(n)$ by approximately $10^{-6}$ and for which $\lambda_{1,1}(C_s)<P_{n+1}(C_s)$, so that~\eqref{polya} fails for $k=n+1$. To do so, it is sufficient to evaluate two of the functions defined by~\eqref{ferrers} at $\theta=s$. That with $\nu=\frac{n-2}{2}$ and $\mu^2=P_1(C_s)+\frac{(n-1)^2}{4}$ is positive and, since $g_{\mu^2}(\nu)<\frac{7}{4}$ for the ball of radius $s$, it follows as above that $\lambda_1(C_s)>P_1(C_s)$, and hence that $s<t_1(n)$. That with $\nu=\frac{n}{2}$ and $\mu^2=P_{n+1}(C_s)+\frac{(n-1)^2}{4}$ is negative, and thus vanishes at some point of $(0,s)$, which means that $\lambda_{1,1}(C_s)<P_{n+1}(C_s)$.
\end{proof}

The programs used in the proof of Theorem~\ref{thmlow}, which take around ten seconds to run, and those used for the numerical results in the next section, are available, together with their output, as ancillary files to the arXiv version of this paper.

%=====================================================================
\section{Numerical results and open questions}\label{sec:numerical}
%=====================================================================

\begin{figure}[htbp]
\centering
\includegraphics[width=0.86\textwidth]{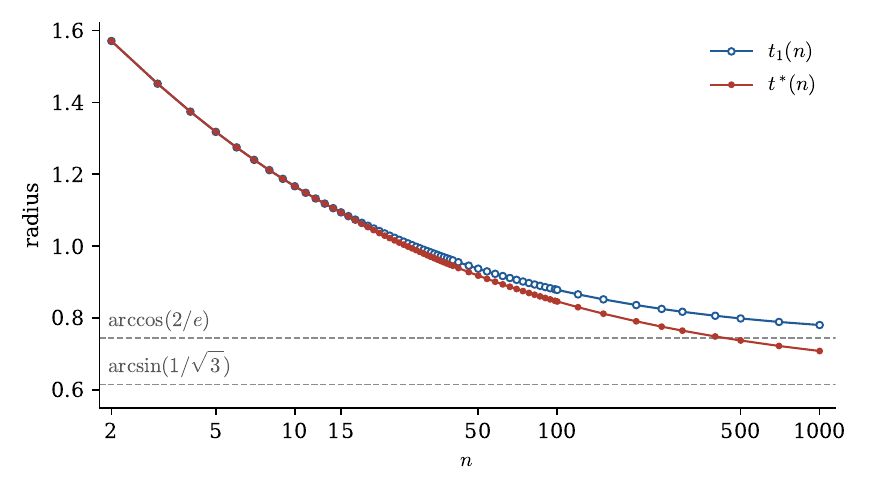}
\caption{The critical radius $t_1(n)$ of the first eigenvalue and the critical radius $t^*(n)$ of the whole spectrum, for $n$ between $2$ and $1000$. The two are the same up to dimension fifteen. The dashed lines are their limits as $n$ goes to infinity, $\arccos(2/e)$ and $\arcsin(1/\sqrt{3})$.}
\label{fig:critical}
\end{figure}

By Theorem~\ref{thmlow}, from dimension sixteen onwards the critical radius is no longer determined by the first eigenvalue. In all the cases which we have computed, the inequality fails first for an eigenvalue corresponding to the first radial level and to spherical harmonics of a certain degree $\ell^*(n)$, when all those of smaller degree are taken into account. The order of this eigenvalue is thus essentially $k^*=D_n(\ell^*(n))$, and it grows quite fast with the dimension, in agreement with the discussion following Theorem~\ref{thmfixed}. Some values are given in Table~\ref{tab:high}, while Figure~\ref{fig:critical} shows both radii for $n$ up to $1000$. For the dimensions in the table we have checked numerically, for several radii between $t_c$ and $t^*(n)$, that no other eigenvalue violates the inequality, while for the remaining dimensions in the figure we only considered the first radial level.

\begin{table}[htbp]
\centering
\caption{The radii $t_1(n)$ and $t^*(n)$, and the degree and order of the eigenvalue for which P\'olya's inequality fails first.}
\label{tab:high}
\begin{tabular}{rrrrr}
\toprule
$n$ & $t_1(n)$ & $t^*(n)$ & $\ell^*(n)$ & $k^*$ \\
\midrule
$16$ & $1.08353$ & $1.08305$ & $1$ & $17$ \\
$20$ & $1.04913$ & $1.04449$ & $1$ & $21$ \\
$30$ & $0.99418$ & $0.98393$ & $2$ & $495$ \\
$50$ & $0.93730$ & $0.91809$ & $3$ & $23375$ \\
$100$ & $0.87842$ & $0.84616$ & $9$ & $4.2\times 10^{12}$ \\
$200$ & $0.83616$ & $0.79093$ & $25$ & $1.0\times 10^{33}$ \\
$500$ & $0.79888$ & $0.73755$ & $89$ & $1.9\times 10^{107}$ \\
$1000$ & $0.78060$ & $0.70827$ & $231$ & $3.6\times 10^{256}$ \\
\midrule
$\infty$ & $0.74401$ & $0.61548$ & & \\
\bottomrule
\end{tabular}
\end{table}

There are some questions which remain open. First, it would be interesting to have a proof that for $n\geq 16$ the eigenvalue which determines the critical radius is as described above. Secondly, the convergence of $t^*(n)$ to $t_c$ is quite slow. A formal computation suggests that
\[
 t^*(n) = t_c + \fr{1}{\sqrt{2}}\left(\fr{5|a_1|}{3}\right)^{3/5}n^{-2/5} + \bo\left(n^{-3/5}\ln n\right) \;\mbox{ as } n\to+\infty,
\]
where $a_1\approx -2.3381$ is the first zero of the Airy function, and that it is attained by whispering gallery modes for which $\ell^*(n)$ is of the order of $n^{6/5}$. This is in agreement with the values which we obtained from the first radial level for $n$ up to $10^8$, but we do not have a proof. It is also natural to ask whether $t^*(n)$ is decreasing in $n$, as the values in Tables~\ref{tab:low} and~\ref{tab:high} suggest. Finally, although Theorem~\ref{phasebound} is specific to Dirichlet boundary conditions, the approach in Sections~\ref{sec:level} and~\ref{sec:higher} could also be of interest in the case of Neumann boundary conditions, where the inequality in P\'olya's conjecture is reversed and the effect of the curvature should then be favourable.

\subsection*{Methodology and use of AI tools}
This paper is the result of a series of conversations, held during the month of December 2026, with two AI systems, namely, Claude (Anthropic, models Opus~5.5 and~5.6) and Gemini (Google, models~4 Neon and~4 Carbon, used through Antigravity). These AI models were used to explore the questions posed by us within the context of a long-term project to understand extensions of P\'olya's conjecture to manifolds and, in particular, spheres~\cite{frmasa,frsa2}. We started with a numerical exploration of the problem, with programs and code written by the models, in particular to perform a preliminary check on our conjecture that P\'{o}lya's inequality on $\Sp^2$  should hold for all geodesic discs with radii smaller than $\pi/2$. We then directed and worked with the models to find proofs, asked them to write the programs and successive versions of the text, and to search the literature. Our part was to pose the questions, to choose the direction to follow at each stage, and to decide upon methods of proof and which results to include and in which form. The two systems worked on a common set of files, and each of the results given here was obtained by one of them and checked by the other. Some final checks were carried out using Claude (Fable 5.2).

We began by asking for which radii the first eigenvalue satisfies P\'olya's inequality, and how this changes with the dimension, and then went on to study higher eigenvalues. Gemini found that for each fixed eigenvalue the critical radius converges to $\arccos(2/e)$, that from dimension sixteen onwards the first eigenvalue is no longer the critical eigenvalue, and that, due to whispering gallery modes, the limit of the critical radius of the whole spectrum is at most $\arcsin(1/\sqrt{3})$, which it conjectured to be its value. We then asked for arguments which would avoid counting lattice points, and Claude proposed to use convexity in order to sum over the multiplicities. This reduced the problem to a bound for the phase of Ferrers functions, which was proved by Gemini, and to an explicit inequality in two variables, and led to a first proof that $\arcsin(1/\sqrt{3})$ is a lower bound for the critical radius in dimensions three and higher. This was analytic for large $n$ and computer-assisted for the remaining values. After completing the two-dimensional case, Gemini wrote a first manuscript, and we then discussed an analytic proof of the lower bound, valid in every dimension, asked for the exact critical radius in low dimensions, and directed the models to obtain simpler proofs of the remaining results. This led us to Theorems~\ref{thmlow} and~\ref{thmphase}, to the proofs which are given here, and to the present text. The counterexample in Remark~\ref{higher} was found by Claude while checking the literature.

Gemini was then asked to check all the proofs step by step and, with programs of its own, repeated the computations in the proof of Theorem~\ref{thmlow} and part of those in the last section. We finally discussed why a positive value of a radius which is valid in all dimensions should exist at all. An explanation is provided at the end of the Introduction and in Remark~\ref{averages}, which are partially based on Gemini's answer, except for inequality~\eqref{gap}, which was obtained by Claude when checking it.

The mistakes which were found along the way were made by both systems, mostly in numerical values, in references, and in statements which claimed more than what had been proved, and they have been corrected. All mathematical arguments, analytic calculations and conclusions were independently and extensively checked and edited by the authors, who take full responsibility for the scientific content of the paper.

\subsection*{Acknowledgements} Both authors were partially supported by the Funda\c c\~{a}o para a Ci\^{e}ncia e a Tecnologia (Portugal) through project UID/00208/2025. P.F. had computational resources and platform access through a complimentary access grant from the Google {\it Antigravity for Science} program.


\begin{thebibliography}{99}
\bibitem[BB]{bebe}
P. B\'erard and G. Besson,
Spectres et groupes cristallographiques. II: domaines sph\'eriques,
{\it Ann. Inst. Fourier (Grenoble)} {\bf 30} (1980), no.~3, 237--248.

\bibitem[Ber]{bere}
F. A. Berezin,
Covariant and contravariant symbols of operators,
{\it Izv. Akad. Nauk SSSR Ser. Mat.} {\bf 36} (1972), 1134--1167.

\bibitem[Berg]{berg}
S. M. Berge,
Eigenvalues of the Laplacian on balls with spherically symmetric metrics,
{\it Anal. Math. Phys.} {\bf 13} (2023), Paper No.~14.

\bibitem[BF]{bofr}
D. Borisov and P. Freitas,
The spectrum of geodesic balls on spherically symmetric manifolds,
{\it Comm. Anal. Geom.} {\bf 25} (2017), 507--544.

\bibitem[BLPS]{blps}
D. Buoso, P. Luzzini, L. Provenzano and J. Stubbe,
Semiclassical estimates for eigenvalue means of Laplacians on spheres,
{\it J. Geom. Anal.} {\bf 33} (2023), Paper No.~280.

\bibitem[Cha]{chav}
I. Chavel,
{\it Eigenvalues in Riemannian Geometry},
Pure and Applied Mathematics {\bf 115}, Academic Press, Orlando, FL, 1984.

\bibitem[DZ]{dazh}
G. Dai and L. Zhao,
P\'olya's conjecture for hyperbolic balls and Berezin--Li--Yau type inequalities,
preprint, arXiv:2611.13910 (2026).

\bibitem[FLPS]{flps1}
N. Filonov, M. Levitin, I. Polterovich and D. A. Sher,
P\'olya's conjecture for Euclidean balls,
{\it Invent. Math.} {\bf 234} (2023), 129--169.

\bibitem[FMS]{frmasa}
P. Freitas, J. Mao and I. Salavessa,
P\'olya-type inequalities on spheres and hemispheres,
{\it Ann. Inst. Fourier (Grenoble)} {\bf 75} (2025), 979--1051.

\bibitem[FS1]{frsa}
P. Freitas and I. Salavessa,
Families of non-tiling domains satisfying P\'olya's conjecture,
{\it J. Math. Phys.} {\bf 64} (2023), 121503.

\bibitem[FS2]{frsa2}
P. Freitas and I. Salavessa,
Spherical $n-$lunes: billiards and eigenvalues,
preprint, arXiv:2608.09557 (2026).

\bibitem[FW]{frwa}
P.\ Freitas and R.Z.~Wang,
P\'{o}lya's conjecture on $\mathbb{S}^1 \times \R$ (2025), preprint arXiv:2506.04341.

\bibitem[GMWZ]{gumiwazh}
J. Guo, C. Miao, W. Wang and G. Zhan,
Improvement of P\'olya's conjecture for balls and cylinders,
{\it Sci. China Math.} (2026), published online; arXiv:2511.17050.

\bibitem[Har]{harm}
S. Harman,
Scaling inequalities and limits for Robin and Dirichlet eigenvalues,
{\it J. Math. Anal. Appl.} {\bf 544} (2025), 129082.

\bibitem[Joh]{joha}
F. Johansson,
Arb: efficient arbitrary-precision midpoint-radius interval arithmetic,
{\it IEEE Trans. Comput.} {\bf 66} (2017), 1281--1292.

\bibitem[LL]{lala}
J. J. Langford and R. S. Laugesen,
Scaling inequalities for spherical and hyperbolic eigenvalues,
{\it J. Spectr. Theory} {\bf 13} (2023), 263--296.

\bibitem[Lap]{lapt}
A. Laptev,
Dirichlet and Neumann eigenvalue problems on domains in Euclidean spaces,
{\it J. Funct. Anal.} {\bf 151} (1997), 531--545.

\bibitem[LY]{liya}
P. Li and S.-T. Yau,
On the Schr\"odinger equation and the eigenvalue problem,
{\it Comm. Math. Phys.} {\bf 88} (1983), 309--318.

\bibitem[NG]{nggr}
B.-T. Nguyen and D. S. Grebenkov,
Localization of Laplacian eigenfunctions in circular, spherical, and elliptical domains,
{\it SIAM J. Appl. Math.} {\bf 73} (2013), 780--803.

\bibitem[NIST]{nist}
F. W. J. Olver, D. W. Lozier, R. F. Boisvert and C. W. Clark (eds.),
{\it NIST Handbook of Mathematical Functions},
Cambridge University Press, Cambridge, 2010.

\bibitem[P\'ol1]{poly1}
G. P\'olya,
{\it Mathematics and Plausible Reasoning}, Vol. II,
Princeton University Press, Princeton, NJ, 1954.

\bibitem[P\'ol2]{poly2}
G. P\'olya,
On the eigenvalues of vibrating membranes,
{\it Proc. London Math. Soc.} (3) {\bf 11} (1961), 419--433.

\bibitem[Ray]{rayl}
Lord Rayleigh,
The problem of the whispering gallery,
{\it Philos. Mag.} (6) {\bf 20} (1910), 1001--1004.

\bibitem[Sze]{szeg}
G. Szeg\H{o},
{\it Orthogonal Polynomials}, 4th ed.,
Amer. Math. Soc. Colloq. Publ. {\bf 23}, Amer. Math. Soc., Providence, RI, 1975.

\end{thebibliography}
\end{document}